%% file: main.tex
\documentclass{amsart}

\usepackage{amssymb,amsmath,amsthm,verbatim}
\usepackage{comment}	\excludecomment{mysection} % inside mysection everything will be comments
\usepackage{bm} % bold inside math equns
\usepackage{tikz} %tikz figures
\usepackage{tikz-cd} % Mandatory package for commutative diagrams
\usepackage{float} %figure positions
\usetikzlibrary{shapes}
\usepackage{enumitem}
\usepackage{verbatim} % A good package to expose codes in your work
\usepackage{mathabx} % use \precneq
\usetikzlibrary{calc}
\allowdisplaybreaks %this allows equation breaks into pages
\usepackage[colorlinks,citecolor=red,urlcolor=blue,bookmarks=false,hypertexnames=true]{hyperref} 

\newtheorem{theorem}{Theorem}

\newtheorem{proposition}[theorem]{Proposition}
\newtheorem{lemma}[theorem]{Lemma}
\newtheorem{example}[theorem]{Example}
\numberwithin{equation}{section}

\newcommand{\ttt}[1]{\tilde{#1}}
\newcommand{\norm}[1]{\left| #1 \right|}
\DeclareMathOperator{\Aut}{Aut}

\begin{document}

\author{Supun T. Samarakoon}
\title{Growth of Cyclic Invariant Groups Acting on Binary Rooted Tree}

\input{0_Abstract}

\maketitle

\section{Introduction}\label{sec:intro}

The study of the growth of finitely generated groups goes back to the work of A.~S.~\v{S}varc \cite{Svarc55} and J.~Milnor \cite{Milnor68c}. In 1968, Milnor asked whether every finitely generated group has either polynomial or exponential growth \cite{Milnor68}. By a theorem of M.~Gromov, the groups of polynomial growth are precisely the virtually nilpotent ones \cite{Gromov81}. Milnor's question was answered by R.~Grigorchuk, who showed that an infinite torsion group constructed in \cite{Grig80} has intermediate growth, that is, growth faster than any polynomial and slower than any exponential function \cite{Grig83,Gri84}.
 
This group, now called the first Grigorchuk group, acts on the binary rooted tree. Its growth function $\gamma$ satisfies $\exp(n^{1/2})\preceq\gamma(n)$ \cite{Gri84}. Bartholdi \cite{Bartholdi98}, and independently Muchnik and Pak \cite{MuchnikPak01}, proved that $\gamma(n)\preceq\exp(n^{\alpha_0})$, where $\alpha_0=\log 2/\log(2/\eta)\approx 0.767$ and $\eta$ is the real root of $x^3+x^2+x-2$. Erschler and Zheng \cite{ErschlerZheng20} showed that this exponent is optimal.

In \cite{Gri84}, Grigorchuk also introduced the family $\{G_\omega : \omega\in\{0,1,2\}^{\mathbb{N}}\}$, which contains uncountably many groups of intermediate growth. Another relative of the first Grigorchuk group is Grigorchuk's overgroup, studied by Bartholdi and Grigorchuk \cite{BG02}. It contains the first Grigorchuk group, has intermediate growth, and, unlike the latter, has elements of infinite order. The corresponding family of generalized overgroups was studied in \cite{Sam20,Sam22}.

In this paper we consider a construction governed by linear algebra over $\mathbb{Z}_2$. Let $p \geq 3$ be odd and let $U$ be a subgroup of $\mathbb{Z}_2^p$ invariant under the cyclic shift. Each $u\in U$ determines a directed automorphism $b_u$ along the ray $1^\infty$ with spinal representation $u^\infty$, and we define
\[
  G_p^U=\langle a,\, b_u \mid u\in U\rangle ,
\]
where $a$ is the rooted automorphism that exchanges the two subtrees at the root. Invariance of $U$ under the shift ensures that the sections of elements of the first level stabilizer again belong to $G_p^U$.
 
Cyclic shift invariant subgroups of $\mathbb{Z}_2^p$ correspond to ideals of $\mathbb{Z}_2[x]/(x^p-1)$. For an odd prime $p$, this shows that there are exactly $2^{1+(p-1)/\mathrm{ord}_p(2)}$ of them. Four occur for every odd $p\geq 3$: the trivial subgroup, the subgroup generated by $(1,\dots,1)$, the subgroup $V$ of vectors of even weight, and $\mathbb{Z}_2^p$. The first two yield the group of order two and the infinite dihedral group. Our main result concerns the remaining two.

\begin{theorem}\label{thm:main}
Let $p\ge 3$ be an odd prime. The groups $G_p^V$ and $G_p^{\mathbb{Z}_2^p}$ have intermediate growth. Moreover,
\[
\exp\left(n^{1/2}\right)\preceq\gamma_V(n)\preceq\exp\left(n^{\alpha}\right), \qquad \alpha=\log_A(A-1),\quad A=2^p(4p-4),
\]
and, for every $\epsilon>0$,
\[
\exp\left(\frac{n}{\log^{2+\epsilon}n}\right)\preceq\gamma_{\mathbb{Z}_2^p}(n)\preceq\exp\left(\frac{n\log\log n}{\log n}\right).
\]
\end{theorem}

For $p=3$, the group $G_3^V$ is the first Grigorchuk group and $G_3^{\mathbb{Z}_2^3}$ is Grigorchuk's overgroup, so the theorem places these classical examples in a larger family. For $p=3$ sharper or identical bounds are already available \cite{ErschlerZheng20,Sam20}.

The lower bounds follow by locating inside our groups suitable groups $G_\omega$ and generalized overgroups $\ttt{G}_\omega$ with $\omega=(012^{p-2})^\infty$. The upper bounds rely on length contraction: on passing to the sections at level $p$ of an element of the level stabilizer, the total word length decreases by a definite factor, for all elements in the case of $V$, and under a condition on the frequencies of the generators in the case of $\mathbb{Z}_2^p$.
 
The paper is organized as follows. Sections~\ref{sec:growth intro} and \ref{sec:gps on trees} recalls the necessary background on growth of groups, groups acting on rooted trees, and spinal groups. Section~\ref{sec:cyclic} classifies the cyclic shift invariant subgroups of $\mathbb{Z}_2^p$. Section~\ref{sec:cigat} defines the groups $G_p^U$ and establishes the contraction estimates, and Section~\ref{sec:growth of cigat} proves the growth bounds.

%%%%%%%%%%%%%%%%

\section{Growth of groups}\label{sec:growth intro}
 
Let $G$ be a group generated by a finite set $S=S^{-1}$. The \textit{length} $|g|$ of $g\in G$ is the length of a shortest word, called a \textit{geodesic word}  over $S$ representing $g$. We write $Ball(n)=\{g\in G \mid |g|\leq n\}$ and call $\gamma_{G,S}(n)=|Ball(n)|$ the \textit{growth function}.
 
For functions $f_1,f_2\colon\mathbb N\to\mathbb R_+$ we write $f_1\preceq f_2$ if there is an integer $C\ge1$ such that $f_1(n)\le f_2(Cn)$ for all $n\ge1$, and $f_1\sim f_2$ if $f_1\preceq f_2$ and $f_2\preceq f_1$. If $S'$ is another finite symmetric generating set, then each element of $S$ is a word of bounded length over $S'$, and conversely. Hence $\gamma_{G,S}\sim\gamma_{G,S'}$, and we write $\gamma_G$ for the equivalence class.
 
Since $Ball(m+n)\subseteq Ball(m)Ball(n)$, the growth function is submultiplicative: $\gamma_G(m+n)\le\gamma_G(m)\gamma_G(n)$. By Fekete's lemma \cite{Fekete23} (see also \cite{dlH00}), the limit
\[
  \rho=\lim_{n\to\infty}\gamma_G(n)^{1/n}\ge1
\]
exists. The quantity $\rho$ is called the \textit{growth index}. The group $G$ has \textit{exponential growth} if $\rho>1$ and \textit{subexponential growth} if $\rho=1$. It has \textit{polynomial growth} if $\gamma_G(n)\leq Cn^d$ for some $C,d>0$ and all $n\geq 1$. It has \textit{intermediate growth} if its growth is subexponential but not polynomial.

For example, $\mathbb Z^d$ has polynomial growth of degree $d$, while a free group of rank at least two has exponential growth.

Let $H\leq G$ be finitely generated. Then, each of the generators of $H$ is a word of bounded length over $S$, and therefore $\gamma_H\preceq\gamma_G$.
 
\begin{lemma}\label{lem:ball and H}
Let $H\leq G$ have finite index $K$. Then $\norm{Ball(n)} \leq K\, \norm{H\cap Ball(n+K)}$.
\end{lemma}
 
\begin{proof}
Choose in each right coset of $H$ a representative $u$ of minimal length. The prefixes of a shortest word for $u$ lie in distinct right cosets, so $\norm{u} \leq K-1$. Every $g\in Ball(n)$ can be written as $g=hu$ with $h\in H$ and $u$ such a representative, and $\norm{h}\leq n+K-1$. Hence
\[
\norm{Ball(n)} \leq K\, \norm{H(n+K-1)} \leq K\, \norm{H(n+K)}.
\]
\end{proof}
 
By Gromov's theorem \cite{Gromov81}, a finitely generated group has polynomial growth if and only if it is virtually nilpotent. Solvable groups \cite{Milnor68s,Wolf68} and linear groups \cite{Tits72} have either polynomial or exponential growth. Since a finitely generated nilpotent torsion group is finite, an infinite finitely generated torsion group is not virtually nilpotent. Consequently, an infinite finitely generated torsion group of subexponential growth has intermediate growth.

The first groups of intermediate growth were constructed by Grigorchuk \cite{Grig83,Gri84}. In particular, $G_\omega$ has intermediate growth whenever $\omega\in\{0,1,2\}^{\mathbb N}$ is not eventually constant \cite{Gri84}. Grigorchuk’s Gap Conjecture states that every finitely generated group whose growth function satisfies $\gamma_G(n)\prec\exp(\sqrt n)$ has polynomial growth \cite{Gri91,Gri14}. It is open in general, but it holds for residually finite $p$-groups \cite{Gri89} and, more generally, for residually nilpotent groups \cite{LM91}. In particular, it applies to every finitely generated group of automorphisms of the binary tree, since such a group is residually a finite $2$-group. For residually soluble groups, Wilson proved that a gap holds with $\exp(n^{1/6})$ in place of $\exp(\sqrt n)$ \cite{Wil11}, and Eberhard and Maini have recently improved the exponent to any $\beta<1/4$ \cite{EM25}. For arbitrary groups, Shalom and Tao showed that a group which is not virtually nilpotent has growth at least $n^{(\log\log n)^{c}}$ for some $c>0$ \cite{ST10}.

The basic method of proving that a self-similar group has subexponential growth is to show that lengths decrease when one passes to sections.
 
\begin{proposition}\label{prop:contraction}
Let $H\le G$ have finite index $K$, and let $\psi\colon H\to G^J$, $h\mapsto(h_1,\dots,h_J)$, be an injective map. Suppose that there are constants
$0<\eta<1$ and $C\ge0$ such that $\sum_{i=1}^J|h_i|\le\eta|h|+C$ for all $h\in H$. Then $G$ has subexponential growth.
\end{proposition}
 
\begin{proof}
Let $\delta>0$. There is a constant $C_\delta>0$ such that $\gamma_G(m)\le C_\delta(\rho+\delta)^m$ for all $m\ge0$, where $\rho$ is the growth index. Put $M=\lfloor\eta(n+K)+C\rfloor$. By Lemma~\ref{lem:ball and H} and the injectivity of $\psi$,
\[
  \gamma_G(n)\le K\sum_{n_1+\dots+n_J\le M}\ \prod_{i=1}^J\gamma_G(n_i) \le K(M+1)^J C_\delta^J(\rho+\delta)^M .
\]
Taking $n$--th roots and letting $n\to\infty$, we obtain $\rho\le(\rho+\delta)^\eta$. Since $\delta$ is arbitrary, $\rho\le\rho^\eta$, and hence $\rho=1$.
\end{proof}

A quantitative refinement of this argument yields upper bounds of the form $\exp(n^\alpha)$ with $\alpha<1$; see \cite{Bartholdi98,MuchnikPak01}. When contraction holds only for elements in which no directed generator dominates, one obtains weaker bounds, such as 
\[\exp\left(\frac{n\log\log n}{\log n} \right)\] 
(see \cite{Ers04}). Lower bounds are often obtained from a subgroup whose growth is already known.

%%%%%%%%%%%%%%%%%%%%%%%

\section{Groups Acting on Trees}\label{sec:gps on trees}

Let $X = \{ 0, 1, \hdots, n-1  \}$ be an alphabet with $n$ symbols. We denote by $X^*$ the set of all finite words over $X$, including the empty word $\emptyset$, and by $X^{\mathbb{N}}$ the set of all infinite sequences over $X$. The labeled regular rooted $n$-ary tree $\mathcal{T}_n$ is the rooted tree whose vertex set is $X^*$, with root $\emptyset$. Two vertices $u,v\in X^*$ are adjacent if and only if $v=ux$ for some $x\in X$. Thus, every vertex has exactly $n$ children, and the infinite rays emanating from the root are naturally identified with the elements of $X^{\mathbb{N}}$. We also use $uv$ to denote the concatenation of two finite words $u,v\in X^*$. A labeled binary rooted tree $\mathcal{T}_2$ is given in Figure~\ref{fig:tree}.

% Node styles
\tikzset{
	% Two node styles for game trees: solid and hollow
	s/.style={circle,draw,inner sep=0,fill=black},
	l/.style={circle,draw,inner sep=0,fill=black,xshift=10},
	r/.style={circle,draw,inner sep=0,fill=black,xshift=-10},
	%    t/.style={regular polygon, regular polygon sides=3,draw,inner sep=2,yshift=3}
}
\begin{figure}[H]
	\centering
	\begin{tikzpicture}[scale=1,font=\footnotesize]
	% Specify spacing for each level of the tree
	\tikzstyle{level 1}=[level distance=10mm,sibling distance=60mm]
	\tikzstyle{level 2}=[level distance=15mm,sibling distance=30mm]
	\tikzstyle{level 3}=[level distance=15mm,sibling distance=15mm]
	\tikzstyle{level 4}=[level distance=10mm,sibling distance=10mm]
	% The Tree
	\node(-1)[s,label=above:{$\emptyset$}]{}
	child{node(0)[s,label=above:{$0$}]{}
		child{node(00)[s,label=left:{${00}$}]{}
			child{node(100)[s,label=below:{${000}$}]{}}
			child{node(101)[s,label=below:{${001}$}]{}}
		}
		child{node(01)[s,label=right:{${01}$}]{}
			child{node(110)[s,label=below:{${010}$}]{}}
			child{node(111)[s,label=below:{${011}$}]{}}
		}
	}
	child{node(1)[s,label=above:{$1$}]{}
		child{node(10)[s,label=left:{${10}$}]{}
			child{node(100)[s,label=below:{${100}$}]{}}
			child{node(101)[s,label=below:{${101}$}]{}}
		}
		child{node(11)[s,label=right:{${11}$}]{}
			child{node(110)[s,label=below:{${110}$}]{}}
			child{node(111)[s,label=below    :{${111}$}]{}}
		}
	};
	% information set
	%\draw[dashed,rounded corners=10]($(1) + (-.2,.25)$)rectangle($(2) +(.2,-.25)$);
	% Subgame
	%\draw[dotted, thick, red, rounded corners=15]($(4) + (-.4,1.75)$)rectangle($(5) +(.4,-.5)$);
	% specify mover at 2nd information set
	\node(1111)[yshift=-20] at ($(111)$) {};
	%    \node[s,xshift=15,yshift=-40] at ($(111)$) {};
	%    \node[s,xshift=22.5,yshift=-60] at ($(111)$) {};
	\node(11111)[yshift=-80,label=below:{$1^\infty \in \partial T_2$}] at ($(111)$) {};
	\draw[dashed,line width=1 pt] (1111) to (11111);
	%    \node[s,xshift=10,yshift=-10] at ($(111)$) {};
	\end{tikzpicture}
	\caption{Labeled binary rooted tree $T_2$}
\label{fig:tree}
\end{figure}
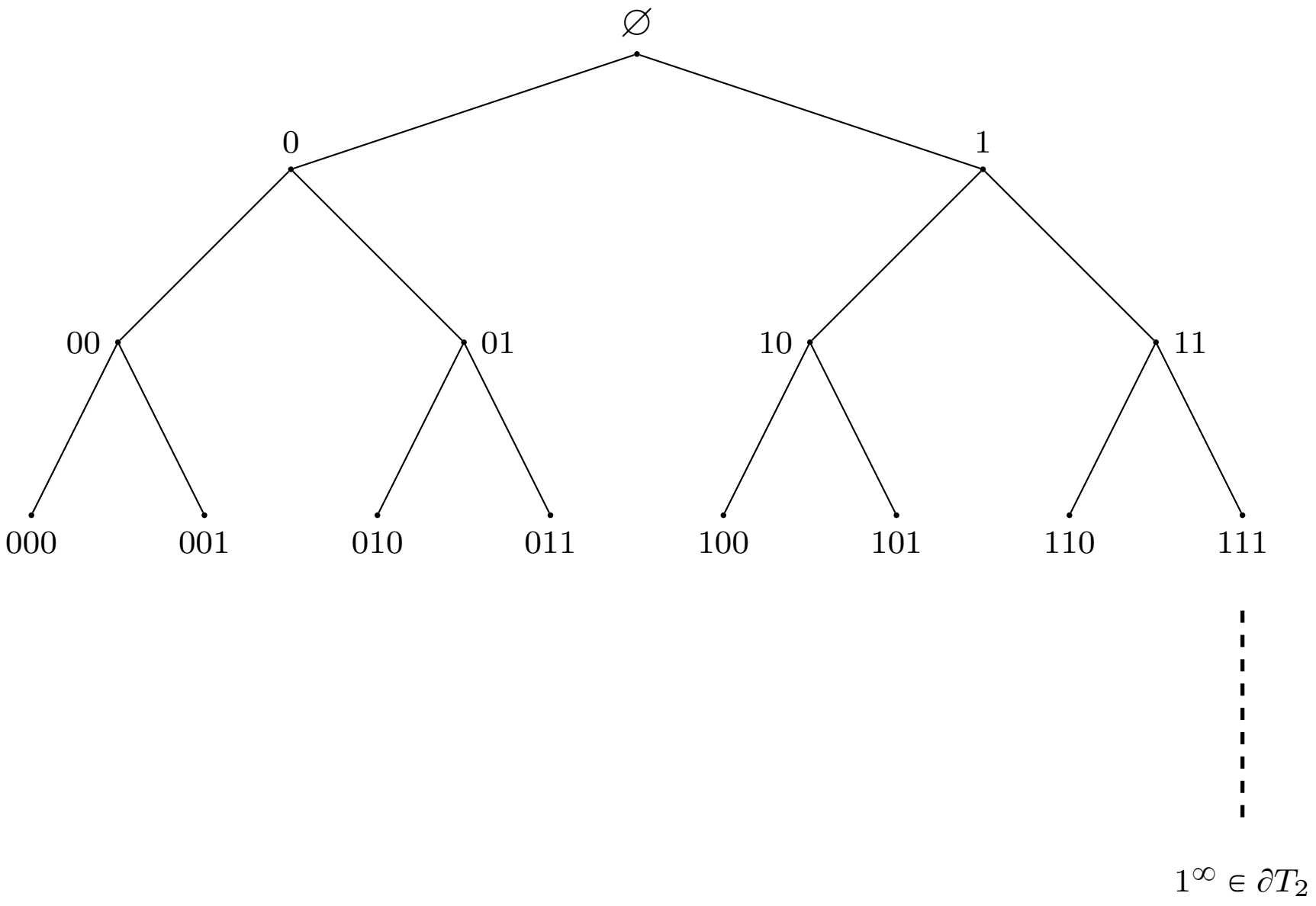

Let $\Aut(\mathcal{T}_n)$ denote the group of automorphisms of $\mathcal{T}_n$ that fix the root and preserve the tree structure. More precisely, an element $g\in\Aut(\mathcal{T}_n)$ is a bijection from the vertex set of $\mathcal{T}_n$ onto itself such that $g(\emptyset)=\emptyset$ and, for any two vertices $u$ and $v$, the vertices $u$ and $v$ are adjacent if and only if $g(u)$ and $g(v)$ are adjacent.

For $g \in \Aut(\mathcal{T}_n), v \in \mathcal{T}_n$, there is a unique automorphism $g|_v \in \Aut(\mathcal{T}_n)$ and a permutation $\sigma_v(g)$ of the alphabet $X$, such that $g(vu) = g(v)  g|_v(u)$, for all $u \in \mathcal{T}_n$, and $g(vx)=g(v)\sigma_v(g)(x)$ for each $x\in X$. Here $g|_v$ is called the \textit{section of $g$ at $v$} and $\sigma_v(g)$ is called the \textit{local permutation of $g$ at $v$}. This identification is possible because the subtree rooted at any vertex $v$ is naturally isomorphic to the original tree $\mathcal{T}_n$. 

Every automorphism $g\in\Aut(\mathcal{T}_n)$ can be described recursively in terms of its action on the first level (local permutation at root vertex) and its sections at the vertices of that level. In particular, for every $x\in X$ and $v\in X^*$,
\[
g(xv)=\sigma_\emptyset (g)(x)(g|_x)(v).
\]
Accordingly, we write
\[
g=\sigma_\emptyset (g) (g|_0,g|_1,\ldots,g|_{n-1})
\]
and refer to this representation as the \textit{wreath recursion} of $g$. This gives the standard identification
\[
\Aut(\mathcal{T}_n) \cong \operatorname{Sym}(X)\wr\Aut(\mathcal{T}_n),
\]
where $\wr$ denotes the permutational wreath product. In particular, an automorphism is completely determined by its first-level permutation and its sections at the vertices of the first level.

A subgroup $G$ of $\Aut(\mathcal{T}_n)$ is called a \textit{group acting on $\mathcal{T}_n$}. It is called\textit{ self-similar} if, for every automorphism $g\in G$ and for every vertex $v$ of the tree $\mathcal{T}_n$, the section of $g$ at $v$ is again an element of $G$. This property allows the action of an element of $G$ on the entire tree to be described recursively in terms of its action on the first level and the corresponding sections. Self-similar groups have been extensively studied because of their connections with automata theory, dynamical systems, and the theory of groups of intermediate growth; see, for example, \cite{Nekrashevych2005,Grigorchuk2016}.

A particularly important subclass of self-similar groups acting on rooted trees is the class of spinal groups. These groups are generated by two types of automorphisms: rooted automorphisms and directed automorphisms. An automorphism $a\in\Aut(\mathcal{T}_n)$ is called a \textit{rooted automorphism} if all its sections at non-root vertices are trivial. In particular, a rooted automorphism acts nontrivially, if at all, only by permuting the subtrees rooted at the first level.

An automorphism $b\in\Aut(\mathcal{T}_n)$ is called \textit{directed along an infinite ray} $\xi=x_1x_2x_3\cdots$ if its local permutations along $\xi$ are trivial and its local permutations are trivial at every vertex whose distance from $\xi$ is at least two. The ray $\xi$ is then called the \textit{spine of $b$}. Thus, a directed automorphism fixes the first level and its nontrivial local permutations can occur only at vertices adjacent to the spine.

A subgroup $G\leq\Aut(\mathcal{T}_n)$ is called a \textit{spinal group} if it is generated by a subgroup of rooted automorphisms and a subgroup of directed automorphisms having a common spine. In other words, there exist subgroups $A,B\leq\Aut(\mathcal{T}_n)$ such that $A$ consists of rooted automorphisms, $B$ consists of directed automorphisms along a common infinite ray, and
\[
G=\langle A,B\rangle.
\]
For further details on the construction and properties of spinal groups, see \cite{BartholdiGrigorchukSunic2003,Nekrashevych2005}.

We now restrict our attention to groups acting on the binary rooted tree $\mathcal{T}_2$, and hence take $X=\{0,1\}$. Throughout, we fix the spine $\xi=1^\infty=111\cdots$. 

Observe that for any automorphism $g\in\Aut(\mathcal{T}_2)$ that fixes the vertices $1^{n-1}$ and $1^{n-1}0$ for every positive integer $n$, is uniquely determined by all of its sections at the vertices $1^{n-1}0$, for $n\geq 1$. Thus, we identify an infinite sequence of automorphisms $\{g_n\}_{n\geq 1}$ with the unique automorphism $g\in\Aut(\mathcal{T}_2)$ satisfying
\[
g(1^{n-1}0v)=1^{n-1}0g_n(v), \qquad v\in X^*,\quad n\geq 1.
\]
Equivalently, $g|_{1^{n-1}0}=g_n$ for every $n\geq 1$. 

Let $\iota$ denote the identity element of $\Aut(\mathcal{T}_2)$ and let $a\in\Aut(\mathcal{T}_2)$ be the rooted automorphism defined by
\[
a(0v)=1v,\qquad a(1v)=0v,
\]
for every $v\in X^*$.

Now let $b\in\Aut(\mathcal{T}_2)$ be a directed automorphism along the spine $\xi=1^\infty$. By the preceding discussion, $b$ is uniquely determined by the sequence of automorphisms $\{b_n\}_{n\geq 1}$, where $b_n=b|_{1^{n-1}0}$. Since $b$ is directed along $\xi$, its sections can be nontrivial only at vertices of the form $1^{n-1}0$, for $n\geq 1$. Moreover, each such section is a rooted automorphism of $\mathcal{T}_2$. Since the only rooted automorphisms of the binary rooted tree are the identity and $a$, it follows that $b_n\in\{\iota,a\}$ for every $n\geq 1$. Consequently, every directed automorphism along $\xi$ is uniquely determined by a sequence with entries in $\{\iota,a\}$. Identifying the identity automorphism with $0$ and $a$ with $1$, we obtain a one--to--one correspondence between the set of directed automorphisms along $\xi$ and $\{0,1\}^{\mathbb{N}}$. We will call this identification the \textit{spinal representation} of the directed automorphisms.

\begin{figure}[ht]
\centering
\tikzset{
  v/.style={circle,fill,inner sep=1.2pt},
  lab/.style={circle,draw,fill=white,inner sep=1pt,minimum size=13pt,font=\footnotesize}}
% #1, #2, #3 = sections at 0, 10, 110
\newcommand{\spinal}[3]{%
\begin{tikzpicture}[x=8mm,y=10mm]
  \node[v] (r) at (0,0) {};
  \node[lab] (z) at (-1,-1) {$#1$};
  \node[v] (o) at (1,-1) {};
  \node[lab] (oz) at (0,-2) {$#2$};
  \node[v] (oo) at (2,-2) {};
  \node[lab] (ooz) at (1,-3) {$#3$};
  \node[v] (ooo) at (3,-3) {};
  \draw (z)--(r)--(o)--(oo)--(ooo) (o)--(oz) (oo)--(ooz);
  \draw[dashed] (ooo)--(3.7,-3.7);
\end{tikzpicture}}
\begin{minipage}[t]{0.22\textwidth}\centering
\begin{tikzpicture}[x=8mm,y=10mm]
  \node[lab] (r) at (0,0) {$a$};
  \node[v] (z) at (-0.8,-1) {};
  \node[v] (o) at (0.8,-1) {};
  \draw (z)--(r)--(o);
\end{tikzpicture}\\[2pt] $a$
\end{minipage}\hfill
\begin{minipage}[t]{0.37\textwidth}\centering
\spinal{a}{a}{\iota}\\[2pt] $b_1$
\end{minipage}\hfill
\begin{minipage}[t]{0.37\textwidth}\centering
\spinal{a}{\iota}{a}\\[2pt] $b_2$
\end{minipage}
\caption{Portraits of $a$, $b_1$ and $b_2$. A label gives the section at that vertex;
in the first picture, the label $a$ at the root marks the swap of the two subtrees.
Unlabelled vertices have trivial local permutation. The patterns of $b_1$ and $b_2$
repeat with period $3$ along the spine.}
\label{fig:portraits}
\end{figure}
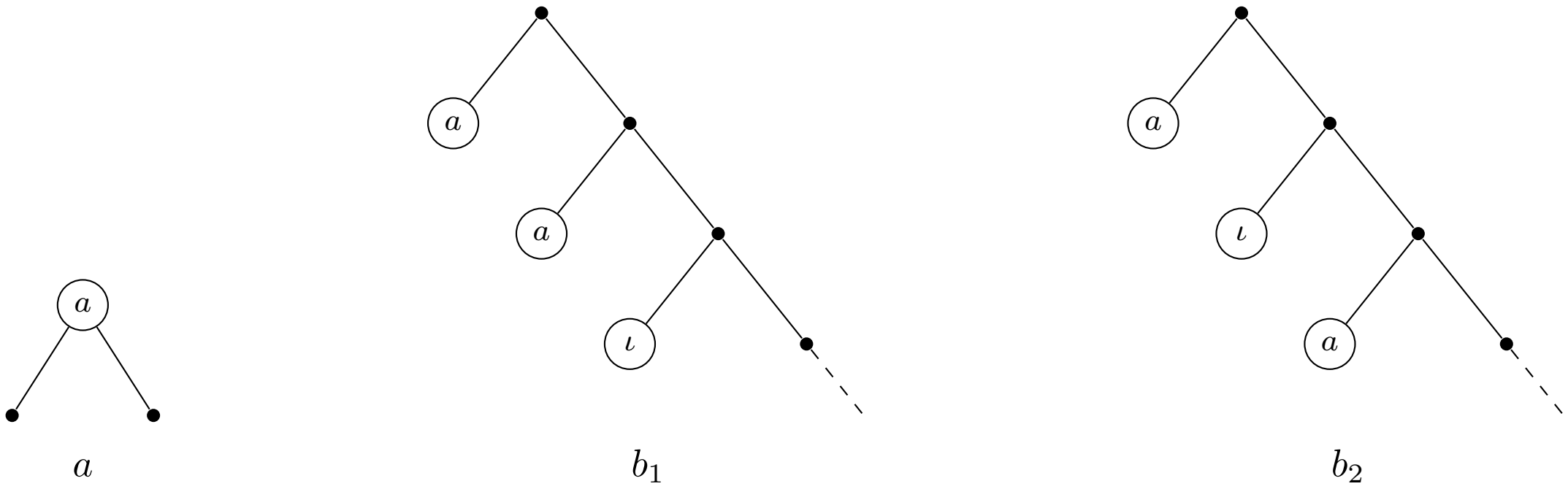

\begin{example}
Let $b_{u_1}$ and $b_{u_2}$ be the directed automorphisms along $1^\infty$ with spinal representations $(110)^\infty$ and $(101)^\infty$, respectively. Thus the sections of $b_{u_1}$ at the vertices $1^{n-1}0$, $n\ge1$, are $a,a,\iota,a,a,\iota,\dots$, and those of $b_{u_2}$ are $a,\iota,a,a,\iota,a,\dots$. Put $b_{u_3}=b_{u_1}b_{u_2}$, whose spinal representation is $(011)^\infty$. The wreath recursions are
\[
  a=\sigma(\iota,\iota),\qquad b_{u_1}=(a,b_{u_2}),\qquad b_{u_2}=(a,b_{u_3}),\qquad b_{u_3}=(\iota,b_{u_1}),
\]
where $\sigma$ is the transposition of $0$ and $1$. Hence $\langle a,b_{u_1},b_{u_2}\rangle$ is the first Grigorchuk group. The portraits of $a$, $b_{u_1}$ and $b_{u_2}$ are shown in Figure~\ref{fig:portraits}.
\end{example}

%%%%%%%%%%%%%%%%%%%%%%%%%

\section{Cyclic Shift Invariant Subgroups}\label{sec:cyclic}

In this section, we define and study cyclic shift invariant subgroups of $\mathbb{Z}_2^p$. In particular, we investigate how many such subgroups are there and what they are.

Let $p$ be an odd prime. We say a subgroup $U$ of $\mathbb{Z}_2^p$ is \textit{cyclic shift invariant} if $T(U) = U$, where $T$ is the \textit{cyclic shift operator}
\begin{equation}\label{eq:cyclic shift op}
    T(a_1, a_2, \ldots, a_p) = (a_p, a_1, \ldots, a_{p-1}); \quad \text{ for } a_1, a_2, \ldots, a_p \in \mathbb{Z}_2.
\end{equation}

Let us consider the group $\mathbb{Z}_2^p$. Since $(0, \ldots, 0)$ and $(1, \ldots, 1)$ are cyclic shift invariant, the subgroups $\langle (0, \ldots, 0) \rangle$ and $\langle (1, \ldots, 1) \rangle$ are cyclic shift invariant. The group $\mathbb{Z}_2^p$ by itself is also cyclic shift invariant. Now let $V$ be the subset containing all the $p$-tuples with even number of 1's (vectors of even weight). Thus,
\begin{align*}
    V & = \left\{ (a_1, \ldots, a_p) \in \mathbb{Z}_2^p \mid \text{even number of } a_1, \ldots, a_p \text{ are 1} \right\} \\
    & = \left\{ (a_1, \ldots, a_p) \in \mathbb{Z}_2^p \mid a_1 + \ldots + a_p = 0 (mod 2) \right\}. 
\end{align*}
It is easy to see that $V$ is a subgroup and it is cyclic shift invariant. We summarize this in the next proposition:

\begin{proposition}\label{prop:cyclic invariant sets 4}
    For each odd prime $p$, there are at least four cyclic shift invariant subgroups of $\mathbb{Z}_2^p$, which are, the trivial subgroup, the group generated by $(1, \dots, 1)$, the subgroup $V$ consisting of vectors of even weight, and the group $\mathbb{Z}_2^p$ itself.
\end{proposition}

Even though the above proposition is written for odd primes $p$, it is also valid for any odd integer $p >1$. It is worthwhile to observe that the above proposition gives a lower bound for the number of cyclic shift invariant subgroups of $\mathbb{Z}_2^p$.

Observe that the group $\mathbb{Z}_2^p$ can be identified with the additive group of the ring $\mathbb{Z}_2[x]/(x^p-1)$ via the identification 
\begin{equation*}
    (a_1, \ldots, a_p) \mapsto a_1 + a_2 x+ \cdots + a_{p}x^{p-1}.
\end{equation*}
Since $x ( a_1 + a_2 x+ \cdots + a_{p}x^{p-1}) = a_1 x+ \cdots + a_{p-1}x^{p-1} + a_p x^p = a_p + a_1 x+ \cdots + a_{p-1}x^{p-1}$ in $\mathbb{Z}_2[x]/(x^p-1)$, under the above correspondence, the cyclic shift operator $T$ on $\mathbb{Z}_2^p$ is multiplication by $x$ in $\mathbb{Z}_2[x]/(x^p-1)$, as shown in the commuting diagram below.
\begin{equation*}
    \begin{tikzcd}
        (a_1, \ldots, a_p) \arrow[r, "T"] \arrow[d, maps to, ""'] & (a_p, a_1, \ldots, a_{p-1}) \arrow[d, maps to, ""] \\
        a_1 + a_2 x+ \cdots + a_{p}x^{p-1} \arrow[r, ""']                 & x ( a_1 + a_2 x+ \cdots + a_{p}x^{p-1})
    \end{tikzcd}
\end{equation*}

\begin{proposition}\label{prop:cyclic invariant vs ideal}
The cyclic shift invariant subgroups of $\mathbb{Z}_2^p$ are precisely the ideals of $\mathbb{Z}_2[x]/(x^p-1)$. Consequently, every cyclic shift invariant subgroup is generated by a divisor of $x^p-1$.
\end{proposition}

\begin{proof}
Let $U$ be a cyclic shift invariant subgroup of $\mathbb{Z}_2^p$ and let $I$ be the image of $U$ in $\mathbb{Z}_2[x]/(x^p-1)$. Since $U$ is a cyclic shift invariant subgroup, $I$ is a subgroup that is closed under multiplication by $x$. For $p(x) \in I$, $xp(x) \in I$ and therefore $q(x) p(x) \in I$ for any $q(x) \in \mathbb{Z}_2[x]/(x^p-1)$. This proves that $I$ is an ideal. If $I$ is an ideal of $\mathbb{Z}_2[x]/(x^p-1)$, then it is closed under multiplication by $x$ and therefore the inverse image of $I$ in $\mathbb{Z}_2^p$ is a cyclic shift invariant subgroup. Therefore, the cyclic shift invariant subgroups of $\mathbb{Z}_2^p$ are precisely the ideals of $\mathbb{Z}_2[x]/(x^p-1)$.

To obtain the second assertion, let $I$ be an ideal of $\mathbb{Z}_2[x]/(x^p-1)$. By the correspondence theorem the ideal $I = J/(x^p-1)$ for some ideal $J$ of $\mathbb{Z}_2[x]$ that contains the ideal $(x^p-1)$. Since $\mathbb{Z}_2$ is a field, $\mathbb{Z}_2[x]$ is a principal ideal domain, and therefore $J$ is principally generated, say $J = (p(x))$. Since $J = (p(x))$ contains $(x^p-1)$, $p(x)$ is a factor of $x^p-1$. Thus, $I$ is generated by a divisor of $x^p-1$. This completes the proof.
\end{proof}

To identify cyclic shift invariant subgroups, it is sufficient to identify irreducible factors of $x^p-1$ in $\mathbb{Z}_2[x]$. Note that $x^p-1 = (x+1) Q_p(x)$, where $Q_p(x) = 1 + x + x^2 + \cdots + x^{p-1}$ is the $p$-th cyclotomic polynomial. \cite[Theorem 2.47 (ii)]{LR97} describes the irreducible factors of $Q_p(x)$, which is restated below.

\begin{theorem}\label{thm:LR97}
Let $p$ be an odd prime and let $m=\mathrm{ord}_p(2)$, the multiplicative order of $2$ modulo $p$, which is the smallest positive integer $n$ such that $2^n \equiv 1 \mod{p}$. Then, there are $\dfrac{p-1}{m}$ many irreducible factors of $Q_p(x)$ in $\mathbb{Z}_2[x]$, and each of the irreducible factors has degree $m$.
\end{theorem}

Given an odd prime $p$, there are $1 + \dfrac{p-1}{\mathrm{ord}_p(2)}$ irreducible factors of $x^p -1$ and therefore there are $2^{ \left(  1 + \dfrac{p-1}{\mathrm{ord}_p(2)} \right) }$ many divisors of $x^p-1$. By Proposition \ref{prop:cyclic invariant vs ideal}, there are $2^{ \left(  1 + \dfrac{p-1}{\mathrm{ord}_p(2)} \right) }$ cyclic shift invariant subgroups of $\mathbb{Z}_2^p$. We summarize this fact in the following theorem.

\begin{theorem}
    For each odd prime $p$, there are exactly $2^{ \left(  1 + \dfrac{p-1}{\mathrm{ord}_p(2)} \right) }$ cyclic shift invariant subgroups of $\mathbb{Z}_2^p$, which are identified with the ideals generated by divisors of $x^p-1$ in $\mathbb{Z}_2[x]$. In particular, when $\mathrm{ord}_p(2) = p-1$, there are exactly four cyclic shift invariant subgroups. 
\end{theorem}

%\textcolor{red}{say something about a minimal generating set for each U. For an example, 0 for trivial, 1 for 1,1,1,1,1,1 , p-1 for even, and p for full set}

%%%%%%%%%%%%%%%%

\section{Cyclic Invariant Group $\bm{G_p^U}$ Acting on $\bm{\mathcal{T}_2}$ }\label{sec:cigat}

Given a cyclic shift invariant subgroup $U$, let $B_U$ be the group acting on $\mathcal{T}_2$ defined by
\begin{equation}
    B_U = \left\{ b_u \mid u \in U \right\},
\end{equation}
where $b_u$ is the directed automorphism with the spinal representation $u^\infty$. We define the cyclic invariant group $G_p^U$ acting on $\mathcal{T}_2$ by
\begin{equation}
    G_p^U = \langle a, B_U \rangle.
\end{equation}
Observe that the identity tuple $(0, \dots, 0)$ is an element of $U$ and $b_{(0, \dots, 0)}$ is the identity automorphism. Since the identity automorphism does not contribute as a generator, we may assume that $B_U$ does not contain $b_{(0, \dots, 0)}$.

When $p=3$ and $U = V = \{(0,0,0), (1,1,0), (1,0,1), (0,1,1)\}$ the proposed group is the first Grigorchuk group, and when $p=3$ and $U = \mathbb{Z}_2^3$ it is the Grigorchuk's overgroup.

We now focus on the four cyclic shift invariant subgroups described in Proposition~\ref{prop:cyclic invariant sets 4}. If $U$ is the trivial subgroup, then $B_U$ is trivial, and hence
\[
G_p^U=\langle a\rangle\cong\mathbb{Z}_2.
\]
If $U$ is the subgroup generated by $(1,\dots,1)$, then $B_U$ is generated by the spinal automorphism $1^\infty$. Consequently,
\[
G_p^U=\langle a,1^\infty\rangle\cong\mathbb{D}_\infty,
\]
where $\mathbb{D}_\infty$ is the infinite dihedral group (see \cite{Gri84}). Therefore, among the four groups under consideration, it remains to examine only the cases in which $U=V$, where $V$ is the cyclic shift invariant subgroup consisting of all $p$-tuples with an even number of entries equal to $1$, and $U=\mathbb{Z}_2^p$. Hereafter, unless otherwise stated, $U$ denotes either $V$ or $\mathbb{Z}_2^p$.

It can be seen that $G-p^U$ is infinite and the torsion elements are of order a power of two. In particular, $G_p^V$ is a torsion group and so is a 2-group. These facts can be proved using induction on word length.

The generators in the set $\{a\}\cup B_U$ of $G_p^U$ satisfy the following relations, which we refer to as the \textit{simple contraction relations}:
\begin{equation}\label{eq:simple_contractions}
a^2=b_u^2=1,\qquad b_u b_v=b_{u+v},\qquad u,v\in U,
\end{equation}
where addition in $U$ is performed coordinate-wise modulo $2$.

Using the simple contraction relations in \eqref{eq:simple_contractions}, any word over the generating set $\{a\}\cup B_U$ can be reduced to a word of the form
\begin{equation}\label{eq:reduced_form}
(a)\,b_1\, a\, b_2\, a\, b_3\,\cdots\, b_{n-1}\,a\, b_n\,(a),
\end{equation}
where $b_i\in B_U$ for $1\leq i\leq n$, and the initial and terminal occurrences of $a$ are optional. We refer to any word of the form \eqref{eq:reduced_form} as a \textit{reduced word}. Consequently, every element $g\in G_p^U$ admits a representation by a reduced word.

Let $H_1$ denote the subgroup of $G_p^U$ consisting of automorphisms with trivial local permutation at the root. Equivalently, $H_1$ consists of those automorphisms that fix the first level of $\mathcal{T}_2$, that is,
\[
H_1=\{g\in G_p^U\mid g(x)=x,\ x\in\{0,1\}\}.
\]
By the reduced form in \eqref{eq:reduced_form}, an element $g\in G_p^U$ belongs to $H_1$ if and only if every word representing $g$ contains an even number of occurrences of $a$. It follows that $H_1$ is an index 2 subgroup and is generated by
\[
\{b_u,b_u^a\mid u\in U\},
\]
where $g^h=h^{-1}gh$ denotes the conjugate of $g$ by $h$. 

Using the wreath recursion, we obtain a \textit{natural embedding}
\[ \label{eq:psi1}
\psi_1:H_1\longrightarrow G_p^U\times G_p^U,
\]
whose restriction to the generators of $H_1$ is given by
\begin{equation}\label{eq:canonical_map_s}
\begin{aligned}
b_u&\longmapsto (u_1,b_{T^{-1}u}),\\
b_u^a&\longmapsto (b_{T^{-1}u},u_1),
\end{aligned}
\end{equation}
where $T$ is the cyclic shift operator defined in \eqref{eq:cyclic shift op}, and $u_1 = \iota, a$ if the first coordinate of $u$ is 0,1, respectively.

Following the definition of $H_1$, for each $n\geq 2$, we define $H_n$ as the subgroup of $G_p^U$ consisting of automorphisms that fix every vertex of $\mathcal{T}_2$ at levels $1,\dots,n$. More precisely,
\[
H_n=\{g\in G_p^U\mid g(v)=v \text{ for every }v\in X^k,\ 1\leq k\leq n\}.
\]
Equivalently, $H_n$ is the kernel of the action of $G_p^U$ on the $n$-th level of $\mathcal{T}_2$. In terms of wreath recursion, for $n\geq 2$, we have
\[
H_n = \{g\in H_1 \mid g|_0,g|_1 \in H_{n-1} \}.
\]
It is straightforward to verify that $H_n$ is a normal subgroup of $G_p^U$. Moreover, the quotient group $G_p^U/H_n$ acts faithfully on the finite binary rooted tree consisting of the first $n$ levels. Since the automorphism group of this finite rooted tree has $2^{2^n-1}$ elements, it follows that $H_n$ is a subgroup of finite index in $G_p^U$, with
\[
[G_p^U:H_n]\leq 2^{2^n-1}.
\]

We now establish a result that will be used in the following section.

\begin{lemma}\label{lem:contraction_estimate_middle}
Let $g\in H_p$, and let $W$ be a reduced word over the alphabet $\{a\}\cup B_U$ representing $g$. For each
$i_1,\ldots,i_p\in\{0,1\}$, let $W_{i_1i_2\cdots i_p}$ denote the reduced word obtained by applying the canonical map in \eqref{eq:canonical_map_s} successively $p$ times, with simple contractions performed at each level. Then
\begin{equation}\label{eq:level_p_single length}
\norm{W_{i_1i_2\cdots i_p}} \leq \frac{\norm{W}-1}{2^p} + 1, \quad \text{ for } i_1,\ldots,i_p\in\{0,1\},
\end{equation}
\begin{equation}\label{eq:level_p_contraction}
\sum_{i_1,\ldots,i_p\in\{0,1\}} \norm{W_{i_1i_2\cdots i_p}} \leq \norm{W}+2^p-1-\sum_{i=1}^p x_i-\sum_{i=1}^{p-1} y_i,
\end{equation}
and
\begin{equation}\label{eq:lower_bound_x}
\sum_{i=1}^p x_i \geq \sum_{i=1}^p \norm{W}_{(*,\dots,*,0,*,\dots,*)} - 2\sum_{i=1}^{p-1}(p-i)y_i.
\end{equation}
Here $\norm{W}$ denotes the length of $W$, and $\norm{W}_{(*,\dots,*,0,*,\dots,*)}$ denotes the number of letters in $W$ of the form $b_{(*,\dots,*,0,*,\dots,*)}$, where the zero occupies the $i$-th coordinate in the summand indexed by $i$. Furthermore, $x_i$ is the number of letters of the form $b_{(0,*,\ldots,*)}$ among the reduced words at level $i-1$ that contribute an identity coordinate under the canonical map. The quantity $y_i$ is the total number of simple contractions performed to obtain the reduced words at level $i$.
\end{lemma}

\begin{proof}
Since $g\in H_p\leq H_1$, the word $W$ contains an even number of occurrences of $a$. Consequently, it can be expressed in the form
\begin{equation}\label{eq:highly_reduced_form}
(b_1^a)\,b_2\,b_3^a\,b_4\,b_5^a\cdots b_{n-3}\,b_{n-2}^a\,b_{n-1}\,(b_n^a),
\end{equation}
where $b_i\in B_U$ for all $1\leq i\leq n$, and the initial and terminal factors $b_1^a$ and $b_n^a$ are optional, depending on whether the first and last letters of $W$, respectively, are conjugates of elements of $B_U$ by $a$.

Applying the canonical map in \eqref{eq:canonical_map_s} to \eqref{eq:highly_reduced_form}, we obtain two words $\ttt{W}_0$ and $\ttt{W}_1$ over the generating set $\{a\}\cup B_U$ such that
\[
W\longmapsto (\ttt{W}_0,\ttt{W}_1).
\]
The words $\ttt{W}_0$ and $\ttt{W}_1$ are not necessarily reduced. Each factor $b_i$ or $b_i^a$ in \eqref{eq:highly_reduced_form} contributes at most one letter to each of these two words. It follows that
\begin{equation}\label{eq:contraction_word}
\norm{\ttt{W}_0},\ \norm{\ttt{W}_1} \leq \frac{\norm{W}-1}{2}+1, \qquad \norm{\ttt{W}_0}+\norm{\ttt{W}_1} \leq \norm{W}+1.
\end{equation}

We can improve the second inequality by accounting for the factors whose first coordinate under the canonical map is the identity $\iota$. Let $x_1$ denote the number of such factors in \eqref{eq:highly_reduced_form}. These are precisely the letters of the form $b_{(0,*,\dots,*)}$. Hence,
\[
x_1=\norm{W}_{(0,*,\dots,*)},
\]
and therefore
\begin{equation}\label{eq:contraction_word_remove_id}
\norm{\ttt{W}_0}+\norm{\ttt{W}_1} \leq \norm{W}+1-x_1.
\end{equation}

Now reduce $\ttt{W}_0$ and $\ttt{W}_1$ by applying simple contractions, and denote the resulting reduced words by $W_0$ and $W_1$, respectively. Let $y_1$ be the total number of simple contractions performed in this process. Since each simple contraction decreases the total word length by at least one, \eqref{eq:contraction_word_remove_id} yields
\begin{equation}\label{eq:contraction_word_remove_id_sc}
\norm{W_0}+\norm{W_1} \leq \norm{W}+1-x_1-y_1.
\end{equation}

Since $g\in H_p$, both $W_0$ and $W_1$ represent elements of $H_{p-1}$. We may therefore apply the same procedure to each of these words. This gives four words at the next level, and the corresponding estimates imply
\begin{equation*}
\norm{W_{i_1 i_2}} \leq \frac{\norm{W_{i_1}} - 1}{2} + 1  \leq \frac{\norm{W} - 1}{2^2} + 1, \quad \text{ for } i_1,i_2 \in \{0,1\},
\end{equation*}
and
\begin{equation*}
\norm{W_{00}}+\norm{W_{01}} +\norm{W_{10}}+\norm{W_{11}} \leq \norm{W_0}+\norm{W_1}+2-x_2-y_2,
\end{equation*}
where $x_2$ is the total number of letters of the form $b_{(0,*,\ldots,*)}$ in $W_0$ and $W_1$, and $y_2$ is the total number of simple contractions performed to obtain the four reduced words. Combining this inequality with \eqref{eq:contraction_word_remove_id_sc}, we obtain
\begin{equation*}
\norm{W_{00}}+\norm{W_{01}} +\norm{W_{10}}+\norm{W_{11}} \leq \norm{W}+2^2-1-x_1-x_2-y_1-y_2.
\end{equation*}

We next establish a lower bound for $x_2$. By definition,
\[
x_2= \norm{W_0}_{(0,*,\dots,*)} +\norm{W_1}_{(0,*,\dots,*)}.
\]
Before reduction, the corresponding number of letters is
\[
\norm{\ttt{W}_0}_{(0,*,\dots,*)} +\norm{\ttt{W}_1}_{(0,*,\dots,*)} = \norm{W}_{(*,0,*,\dots,*)}.
\]
Since each simple contraction can remove at most two letters of the indicated form, we have
\[
x_2\geq \norm{W}_{(*,0,*,\dots,*)}-2y_1.
\]

The same argument applies at every subsequent level. More precisely, for each $1\leq r\leq p$, we obtain
\begin{equation*}
\norm{W_{i_1i_2\cdots i_r}} \leq \frac{\norm{W}-1}{2^r} + 1, \quad \text{ for } i_1,\ldots,i_r\in\{0,1\},
\end{equation*}
\begin{equation}\label{eq:individual_x_bound}
x_r\geq \norm{W}_{(*,\dots,*,0,*,\dots,*)} -2\sum_{i=1}^{r-1}y_i,
\end{equation}
where the zero occupies the $r$-th coordinate. Moreover, at the $r$-th step, the sum of the lengths of all reduced words at level $r$ satisfies
\[
\sum_{i_1,\ldots,i_r\in\{0,1\}} \norm{W_{i_1\cdots i_r}} \leq \sum_{i_1,\ldots,i_{r-1}\in\{0,1\}} \norm{W_{i_1\cdots i_{r-1}}} +2^{r-1}-x_r-y_r.
\]
Iterating this inequality from $r=1$ to $r=p$ gives
\[
\sum_{(i_1,\ldots,i_p)\in\{0,1\}^p} \norm{W_{i_1\cdots i_p}} \leq \norm{W}+2^p-1-\sum_{i=1}^p x_i-\sum_{i=1}^p y_i,
\]
and since $y_p \geq 0$, we obtain \eqref{eq:level_p_contraction}.

Finally, summing the inequalities in \eqref{eq:individual_x_bound} over $r=1,\ldots,p$, we obtain
\begin{align*}
\sum_{r=1}^p x_r &\geq \sum_{r=1}^p \norm{W}_{(*,\dots,*,0,*,\dots,*)} -2\sum_{r=1}^p\sum_{i=1}^{r-1}y_i\\
&= \sum_{r=1}^p \norm{W}_{(*,\dots,*,0,*,\dots,*)} -2\sum_{i=1}^{p-1}(p-i)y_i.
\end{align*}
This establishes \eqref{eq:lower_bound_x} and completes the proof.
\end{proof}

%%%%%%%%%%%%%%%%%%%

\section{Growth of $\bm{G_p^U}$}\label{sec:growth of cigat}

We dedicate this section to prove Theorem \ref{thm:main}. We will restate the theorem here for reference.

\begin{theorem} %rename as thm 1
Let $p\ge 3$ be an odd prime. The groups $G_p^V$ and $G_p^{\mathbb{Z}_2^p}$ have intermediate growth. Moreover,
\[
\exp\bigl(n^{1/2}\bigr)\preceq\gamma_V(n)\preceq\exp\bigl(n^{\alpha}\bigr), \qquad \alpha=\log_A(A-1),\quad A=2^p(4p-4),
\]
and, for every $\epsilon>0$,
\[
  \exp\left(\frac{n}{\log^{2+\epsilon}n}\right)\preceq\gamma_{\mathbb{Z}_2^p}(n) \preceq\exp\left(\frac{n\log\log n}{\log n}\right).
\]
\end{theorem}

\subsection{Growth of $G_p^V$}
We begin by establishing the lower bound for the growth of $G_p^V$. Since $p\geq 3$ is odd, the group $G_p^V$ contains three distinct directed automorphisms
\[
b_{(1,1,0,0,\ldots,0)},\qquad b_{(1,0,1,1,\ldots,1)},\qquad b_{(0,1,1,1,\ldots,1)},
\]
which generate a subgroup isomorphic to the Klein four-group $\mathbb{Z}_2\times\mathbb{Z}_2$. Moreover, the group generated by these three directed automorphisms together with $a$ is precisely the group $G_\omega$ defined in \cite{Gri84}, where $\omega=(0122\cdots 2)^\infty$. By \cite[Theorem 3.3]{Gri84}, the growth of $G_\omega$ is bounded below by $\exp(\sqrt{n})$. Since all four generators belong to $G_p^V$, we have $G_\omega\leq G_p^V$. Consequently, the growth of $G_p^V$ is bounded below by the growth of $G_\omega$. We therefore obtain the following proposition.

\begin{proposition}\label{prop:lower_growth_V}
The growth function $\gamma_V$ of $G_p^V$ satisfies
\[
\gamma_V(n)\succeq \exp\left(n^{1/2}\right).
\]
\end{proposition}

We next establish an estimate that will be used to obtain the upper bound for the growth of $G_p^V$.

\begin{lemma}\label{lem:section_contraction_V}
Let $g\in H_p$, where $H_p$ is the stabilizer of the $p$th level of $G_p^V$. Then
\[
\sum_{i_1,\ldots,i_p\in\{0,1\}} \norm{g|_{i_1i_2\cdots i_p}} \leq \left(1-\frac{1}{4(p-1)}\right)\norm{g}+2^p.
\]
\end{lemma}

\begin{proof}
Let $g\in H_p$, and let $W$ be a geodesic word representing $g$. By Lemma \ref{lem:contraction_estimate_middle}, we have
\begin{equation}\label{eq:level_p_contraction in V}
\sum_{i_1,\ldots,i_p\in\{0,1\}} \norm{W_{i_1i_2\cdots i_p}} \leq \norm{W}+2^p-1-\sum_{i=1}^p x_i -\sum_{i=1}^{p-1}y_i,
\end{equation}
and
\begin{equation}\label{eq:lower_bound_x in V}
\sum_{i=1}^p x_i \geq \sum_{i=1}^p \norm{W}_{(*,\dots,*,0,*,\dots,*)} -2\sum_{i=1}^{p-1}(p-i)y_i.
\end{equation}

We consider two cases. First, suppose that
\[
\sum_{i=1}^p x_i+\sum_{i=1}^{p-1}y_i \geq \frac{1}{4(p-1)}\norm{W}.
\]
Then, by \eqref{eq:level_p_contraction in V},
\[
\sum_{i_1,\ldots,i_p\in\{0,1\}} \norm{W_{i_1i_2\cdots i_p}} \leq \left(1-\frac{1}{4(p-1)}\right)\norm{W}+2^p-1.
\]
Thus, the desired estimate follows in this case.

Now suppose that
\[
\sum_{i=1}^p x_i+\sum_{i=1}^{p-1}y_i < \frac{1}{4(p-1)}\norm{W}.
\]
Since $W$ is a reduced word over $\{a\}\cup B_V$ and $g\in H_p\leq H_1$, it contains an even number of occurrences of $a$. In particular, the number of letters belonging to $B_V$ is at least $(\norm{W}-1)/2$. Furthermore, every element of $V$ has even weight. Since $p$ is odd, every vector in $V$ has at least one zero coordinate. It follows that each letter of $W$ belonging to $B_V$ is counted at least once in the sum
\[
\sum_{i=1}^p \norm{W}_{(*,\dots,*,0,*,\dots,*)}.
\]
Consequently,
\[
\sum_{i=1}^p \norm{W}_{(*,\dots,*,0,*,\dots,*)} \geq \frac{\norm{W}-1}{2}.
\]
Combining this inequality with \eqref{eq:lower_bound_x in V}, we obtain
\begin{align*}
\sum_{i=1}^p x_i &\geq \sum_{i=1}^p \norm{W}_{(*,\dots,*,0,*,\dots,*)} -2\sum_{i=1}^{p-1}(p-i)y_i\\
&\geq \frac{\norm{W}-1}{2} -2\sum_{i=1}^{p-1}(p-i)y_i.
\end{align*}
Using our assumption, this gives
\begin{equation*}
\frac{\norm{W}-1}{2} -2\sum_{i=1}^{p-1}(p-i)y_i +\sum_{i=1}^{p-1}y_i < \frac{1}{4(p-1)}\norm{W}.
\end{equation*}
Rearranging, we get
\begin{align*}
\left(\frac12-\frac{1}{4(p-1)}\right)\norm{W} -\frac12 &< \sum_{i=1}^{p-1}(2p-2i-1)y_i\\
&\leq (2p-3)\sum_{i=1}^{p-1}y_i.
\end{align*}
Therefore,
\[
\sum_{i=1}^{p-1}y_i > \left( \frac{1}{2(2p-3)} -\frac{1}{4(p-1)(2p-3)} \right)\norm{W} -\frac{1}{2(2p-3)}.
\]
Applying this estimate to \eqref{eq:level_p_contraction in V}, and using $x_i\geq 0$, we obtain
\begin{align*}
&\sum_{i_1,\ldots,i_p\in\{0,1\}} \norm{W_{i_1i_2\cdots i_p}}\\
&\quad\leq \left( 1-\frac{1}{2(2p-3)} +\frac{1}{4(p-1)(2p-3)} \right)\norm{W} +2^p-1+\frac{1}{2(2p-3)}\\
&\quad= \left(1-\frac{1}{4(p-1)}\right)\norm{W} +2^p-1+\frac{1}{2(2p-3)}\\
&\quad\leq \left(1-\frac{1}{4(p-1)}\right)\norm{W}+2^p.
\end{align*}
Thus, the desired estimate holds in both cases.

Finally, since each word $W_{i_1i_2\cdots i_p}$ represents the section $g|_{i_1i_2\cdots i_p}$, we have
\[
\norm{g|_{i_1i_2\cdots i_p}} \leq \norm{W_{i_1i_2\cdots i_p}}.
\]
Recalling that $W$ is a minimal-length word representing $g$, we conclude that
\[
\sum_{i_1,\ldots,i_p\in\{0,1\}} \norm{g|_{i_1i_2\cdots i_p}} \leq \left(1-\frac{1}{4(p-1)}\right)\norm{g}+2^p.
\]
This completes the proof of the lemma.
\end{proof}

We are now ready to establish the upper bound for the growth of $G_p^V$.

\begin{proposition}\label{prop:upper_growth_V}
The growth function $\gamma_V$ of $G_p^V$ satisfies
\[
\gamma_V(n)\preceq \exp\left(n^\alpha\right),
\]
where
\[
\alpha= \log_A (A-1), \quad A = 2^p(4p-4).
\]
\end{proposition}

\begin{proof}
Let $K=[G_p^V:H_p]$ denote the index of $H_p$ in $G_p^V$. By Lemma \ref{lem:ball and H}, we have
\[
\norm{Ball(n)}\leq K\, \norm{H_p(n+K)}.
\]

We first estimate the number of elements in $H_p(n+K)$. Let $g\in H_p(n+K)$. Since $g\in H_p$, its sections at the vertices of level $p$ determine $g$. Moreover, by applying the basic contraction estimate successively, we obtain
\[
\norm{g|_{i_1i_2\cdots i_p}} \leq \frac{\norm{g}-1}{2^p}+1 \leq \frac{n+K-1}{2^p}+1
\]
for every $(i_1,\ldots,i_p)\in\{0,1\}^p$.

On the other hand, Lemma \ref{lem:section_contraction_V} implies that at least one of these $2^p$ sections satisfies
\begin{align*}
\norm{g|_{i_1i_2\cdots i_p}} &\leq \frac{1}{2^p} \left[ \left(1-\frac{1}{4(p-1)}\right)\norm{g}+2^p \right]\\
&\leq \frac{4p-5}{2^p(4p-4)}(n+K)+1.
\end{align*}
Consequently, there is at least one choice for a section satisfying this improved bound, while each of the remaining $2^p-1$ sections satisfies the basic contraction estimate. Since an element of $H_p$ is determined by its sections at level $p$, we obtain
\begin{align*}
\norm{H_p(n+K)} &\leq 2^p \norm{Ball\left( \frac{4p-5}{2^p(4p-4)}(n+K)+1 \right)} \\
&\qquad\qquad\cdot \norm{Ball\left( \frac{n+K-1}{2^p}+1 \right)}^{2^p-1}\\
&\leq 2^p \norm{Ball\left( \frac{4p-5}{2^p(4p-4)}(n+K)+1 \right)} \\
&\qquad\qquad\cdot \norm{Ball\left( \frac{4p-4}{2^p(4p-4)}(n+K)+1 \right)}^{2^p-1}.
\end{align*}

Set $A=2^p(4p-4)$. Using the standard submultiplicative estimate $\norm{Ball(mr)}\leq \norm{Ball(r)}^m$ for positive integers $m$, we can bound the preceding expression by
\begin{align*}
\norm{H_p(n+K)} &\leq 2^p \norm{Ball\left(\frac{n+K}{A}+1\right)}^{(4p-5)+(4p-4)(2^p-1)}\\
&= 2^p \norm{Ball\left(\frac{n+K}{A}+1\right)}^{A-1}.
\end{align*}
It follows that
\begin{equation}\label{eq:V_growth_recursive}
\norm{Ball(n)} \leq 2^pK \norm{Ball\left(\frac{n+K}{A}+1\right)}^{A-1}.
\end{equation}
Applying \eqref{eq:V_growth_recursive} repeatedly, we obtain
\begin{align*}
\norm{Ball(n)} &\leq (2^pK)^{1+(A-1)+\cdots+(A-1)^{t-1}}\\
&\quad\cdot \norm{Ball\left( \frac{n+K}{A^t} +\frac{K+1}{A^{t-1}} +\cdots+\frac{K+1}{A}+1 \right)}^{(A-1)^t}.
\end{align*}
Since
\[
1+(A-1)+\cdots+(A-1)^{t-1} \leq (A-1)^t,
\]
we further obtain
\begin{align*}
\norm{Ball(n)} &\leq (2^pK)^{(A-1)^t}\\
&\quad\cdot \norm{Ball\left( \frac{n+K}{A^t} +\frac{K+1}{A^{t-1}} +\cdots+\frac{K+1}{A}+1 \right)}^{(A-1)^t}.
\end{align*}
Choose
\[
t=\lfloor\log_A n\rfloor.
\]
Then
\[
1\leq \frac{n}{A^t}<A \qquad\text{and}\qquad t\leq\log_A n.
\]
Furthermore, we have
\begin{align*}
&\frac{n+K}{A^t} +\frac{K+1}{A^{t-1}} +\cdots+\frac{K+1}{A}+1\\
&\qquad\leq \frac{n}{A^t} +(K+1)\sum_{j=1}^{t}\frac{1}{A^j}+1\\
&\qquad\leq A+K+2.
\end{align*}
Thus,
\begin{align*}
\norm{Ball(n)} &\leq (2^pK)^{(A-1)^t} \norm{Ball(A+K+2)}^{(A-1)^t}\\
&= \left( 2^pK\norm{Ball(A+K+2)} \right)^{(A-1)^t}\\ 
&\leq \left( 2^pK\norm{Ball(A+K+2)} \right)^{(A-1)^{\log_A n}}\\
&= \left( 2^pK\norm{Ball(A+K+2)} \right)^{n^{\log_A(A-1)}}.
\end{align*}
Recalling that
\[
\alpha=\log_A(A-1),
\]
we conclude that
\[
\norm{Ball(n)} \leq C^{n^\alpha},
\]
where
\[
C=2^pK\norm{Ball(A+K+2)}
\]
is independent of $n$. Therefore,
\[
\gamma_V(n)\preceq\exp\left(n^\alpha\right),
\]
as required.
\end{proof}

\subsection{Growth of $G_p^{\mathbb{Z}_2^p}$}
For the remainder of this section, we will be using the notation $U = \mathbb{Z}_2^p$. We now turn to the group $G_p^U$. Since $p\geq 3$, the group $G_p^U$ contains four distinct directed automorphisms
\[
b_{(1,1,0,0,\ldots,0)},\qquad b_{(1,0,1,1,\ldots,1)},\qquad b_{(0,1,1,1,\ldots,1)},\qquad b_{(1,1,1,1,\ldots,1)},
\]
which generate a subgroup isomorphic to the elementary abelian $2$-group $\mathbb{Z}_2\times\mathbb{Z}_2\times\mathbb{Z}_2$. Moreover, the group generated by these four directed automorphisms together with $a$ is precisely the group $\ttt{G}_\omega$ defined in \cite{Sam20}, where $\omega=(0122\cdots 2)^\infty$. By \cite[Proposition 4]{Sam20}, the growth of $\ttt{G}_\omega$ is bounded below by
\[
\exp\left(\frac{n}{\log^{2+\epsilon}(n)}\right).
\]
Since all five generators belong to $G_p^U$, we have $\ttt{G}_\omega\leq G_p^U$. Consequently, the growth of $G_p^U$ is bounded below by that of $\ttt{G}_\omega$. We therefore obtain the following proposition.

\begin{proposition}\label{prop:lower_growth_Z2p}
The growth function $\gamma_{\mathbb{Z}_2^p}$ of $G_p^{\mathbb{Z}_2^p}$ satisfies
\[
\gamma_{\mathbb{Z}_2^p}(n) \succeq \exp\left(\frac{n}{\log^{2+\epsilon}(n)}\right), \quad \text{ for } \epsilon >0.
\]
\end{proposition}

The following lemma gives the contraction estimate needed for the upper bound on the growth of $G_p^U$.

\begin{lemma}\label{lem:section_contraction_Z2p}
Let $\epsilon>0$, and let $\mathcal{D}^\epsilon(n)$ be the set of elements $g\in G$ of length $n$ that are represented by a reduced word $W$ of length $n$ satisfying
\begin{equation}\label{eq:D_inequality}
    \norm{W}_{u}\leq \left(\frac12-\epsilon\right)n  \quad \text{for all } u\neq 0.
\end{equation}
If $g\in H_p\cap\mathcal{D}^\epsilon(n)$, then
\[
\sum_{i_1,\ldots,i_p\in\{0,1\}} \norm{g|_{i_1\cdots i_p}} \leq \left(1-\frac{\epsilon}{2(p-1)}\right)n+2^p.
\]
Moreover, if $c\geq0$ and $\epsilon n\geq(2^p+c)(2p-2)(2p-1)$, then
\[
\sum_{i_1,\ldots,i_p\in\{0,1\}} \norm{g|_{i_1\cdots i_p}} \leq \left(1-\frac{\epsilon}{2p-1}\right)(n-c).
\]
\end{lemma}

\begin{proof}
Let $W$ be a geodesic word for $g$ satisfying \eqref{eq:D_inequality}. By Lemma~\ref{lem:contraction_estimate_middle},
\begin{equation}\label{eq:level_p_contraction in Z2p}
\sum_{i_1,\ldots,i_p} \norm{W_{i_1\cdots i_p}} \leq \norm{W}+2^p-1-\sum_{i=1}^p x_i -\sum_{i=1}^{p-1}y_i,
\end{equation}
and
\begin{equation}\label{eq:lower_bound_x in Z2p}
\sum_{i=1}^p x_i \geq \sum_{i=1}^p \norm{W}_{(*,\dots,*,0,*,\dots,*)} -2\sum_{i=1}^{p-1}(p-i)y_i.
\end{equation}
We consider two cases. Suppose first that
\[
\sum_{i=1}^p x_i+\sum_{i=1}^{p-1}y_i\geq\frac{\epsilon}{2(p-1)}\norm{W}.
\]
Then \eqref{eq:level_p_contraction in Z2p} gives
\[
\sum_{i_1,\ldots,i_p} \norm{W_{i_1\cdots i_p}} \leq \left(1-\frac{\epsilon}{2(p-1)}\right)\norm{W}+2^p-1.
\]
Suppose now that
\[
\sum_{i=1}^p x_i+\sum_{i=1}^{p-1}y_i<\frac{\epsilon}{2(p-1)}\norm{W}.
\]
Since $W$ is reduced and contains an even number of occurrences of $a$, it has at least $(\norm{W}-1)/2$ letters of the form $b_u$. Each of them is counted at least once in
\[
\sum_{i=1}^p \norm{W}_{(*,\dots,*,0,*,\dots,*)}+\norm{W}_{(1,\dots,1)}.
\]
Since $\norm{W}_{(1,\dots,1)}\leq(\frac12-\epsilon)\norm{W}$ by \eqref{eq:D_inequality}, it follows that
\[
\sum_{i=1}^p \norm{W}_{(*,\dots,*,0,*,\dots,*)}\geq \epsilon\norm{W}-\frac12.
\]
Combining this with \eqref{eq:lower_bound_x in Z2p} and the assumption of this case, we get
\[
\epsilon\norm{W}-\frac12-\sum_{i=1}^{p-1}(2p-2i-1)y_i <\frac{\epsilon}{2(p-1)}\norm{W},
\]
that is,
\[
\frac{2p-3}{2(p-1)}\,\epsilon\norm{W}-\frac12<\sum_{i=1}^{p-1}(2p-2i-1)y_i.
\]
Since $2p-2i-1\leq 2p-3$ for $1\leq i\leq p-1$, we obtain
\[
\sum_{i=1}^{p-1}y_i>\frac{\epsilon}{2(p-1)}\norm{W}-\frac{1}{2(2p-3)}.
\]
Applying this to \eqref{eq:level_p_contraction in Z2p} and using $x_i\geq 0$, we obtain
\[
\sum_{i_1,\ldots,i_p} \norm{W_{i_1\cdots i_p}} \leq \left(1-\frac{\epsilon}{2(p-1)}\right)\norm{W}+2^p.
\]
Thus the last inequality holds in both cases. Since $W_{i_1\cdots i_p}$ represents $g|_{i_1\cdots i_p}$ and $\norm{W}=n$, this proves the first estimate. The second estimate follows from the first, because
\[
\left(1-\frac{\epsilon}{2(p-1)}\right)n+2^p \leq \left(1-\frac{\epsilon}{2p-1}\right)(n-c)
\]
is equivalent to
\[
\epsilon n + c\,\epsilon(2p-2) \geq (2^p+c)(2p-2)(2p-1).
\]
\end{proof}

\begin{lemma}\label{lem:not in D}
Let $A>0$, let $\epsilon = A/\log n$, and put $\mathcal{D}_\epsilon = \bigcup_{m\geq0} \mathcal{D}^\epsilon(m)$. Then there is a constant $C_1$ such that, for all sufficiently large $n$,
\[
\norm{Ball(n) \cap \mathcal{D}_\epsilon^c} \leq \exp \left( C_1 \frac{n \log\log n}{\log n} \right).
\]
\end{lemma}

\begin{proof}
Let $g\notin\mathcal{D}_\epsilon$ with $\norm{g}=\ell\leq n$, and let $W$ be a geodesic word for $g$. Note that $\ell\geq1$. Let $t$ be the number of letters of $W$ of the form $b_u$; then $t\leq(\ell+1)/2\leq n$. Since $g \notin \mathcal{D}^\epsilon(\ell)$, there is $u_0\neq0$ such that $\norm{W}_{u_0} > \left(\frac12-\epsilon \right)\ell$. Hence the number $k$ of letters $b_u\neq b_{u_0}$ in $W$ satisfies
\[
k = t - \norm{W}_{b_{u_0}} < \epsilon \ell + \frac 12 \leq \epsilon n + \frac 12 ,
\]
so $k\leq m:=\lfloor\epsilon n+\frac12\rfloor$.

There are at most four choices for the positions of the letters $a$, there are $2^p-1$ choices for $u_0$, there are $\binom{t}{k}\leq\binom{n}{k}$ choices for the positions of the remaining letters $b_u$, and there are at most $2^p-2$ choices for each of them. For $n$
large we have $1\leq m<n$ and therefore $\sum_{k=0}^{m}\binom{n}{k}\leq(ne/m)^m$. It follows that
\[
\norm{ \{g\notin\mathcal{D}_\epsilon : \norm{g}=\ell\} } \leq 4(2^p-1)\left(\frac{(2^p-2)en}{m}\right)^{m}.
\]
Since $\epsilon n/2\leq m\leq2\epsilon n$ for $n$ large, summing over $1\leq\ell\leq n$ gives
\[
\norm{Ball(n) \cap \mathcal{D}_\epsilon^c} \leq 4(2^p-1)\,n\left(\frac{2(2^p-2)e}{A}\log n\right)^{2An/\log n}.
\]
The logarithm of the right-hand side is $O(n\log\log n/\log n)$, which proves the lemma.
\end{proof}

The next lemma is \cite[Lemma 6.4]{Ers04}. 
\begin{lemma} \label{lem:ers lemma}
Let $C\geq8$ be an integer, let $C_1>0$, and let $f\colon \mathbb{N} \to \mathbb{R}_+$ be such that, for all sufficiently large $n$,
\begin{equation}\label{eq:recursion}
  f(n) \leq C \left( \sum_{n_1+\dots+n_C \leq \left(1-\frac{2C}{\log n}\right)n}\ \prod_{i=1}^{C} f(n_i) + \exp \left( C_1 \frac{n \log\log n}{\log n} \right) \right).
\end{equation}
Then there is $C_2>0$ such that $f(n) \leq \exp \left( C_2 n \log\log n/\log n \right)$ for all sufficiently large $n$.
\end{lemma}

\begin{proof}
    See \cite[Lemma 6.4]{Ers04}.
\end{proof}

\begin{proposition}\label{prop:upper_growth_Z2p}
The growth function $\gamma_{\mathbb{Z}_2^p}$ of $G_p^{\mathbb{Z}_2^p}$ satisfies
\[
\gamma_{\mathbb{Z}_2^p}(n) \preceq \exp\left(\frac{n\log\log n}{\log n}\right).
\]
\end{proposition}

\begin{proof}
Let $n$ be a positive integer, $K=[G_p^U:H_p]$, $C = \max \{K, 2^p \}$, and $\epsilon=\dfrac{4C(2p-1)}{\log (n+K)}$. By Lemma~\ref{lem:ball and H},
\begin{equation}\label{eq:split}
  \gamma_U(n)  \leq K \norm{H_p(n+K)} \leq C \left( \norm{H_p(n+K) \cap \mathcal{D}_\epsilon} + \norm{Ball(n+K) \cap \mathcal{D}_\epsilon^c} \right).
\end{equation}
Let $g\in H_p(n+K)\cap\mathcal{D}_\epsilon$. Then $\norm{g}\leq n+K$, and for $n$ large we have $\epsilon(n+K)\geq(2^p+K)(2p-2)(2p-1)$. By the first estimate of Lemma~\ref{lem:section_contraction_Z2p}, followed by the computation at the end of its proof with $n+K$ in place of $n$ and $c=K$,
\[
\sum_{i_1,\ldots,i_p} \norm{g|_{i_1\cdots i_p}} \leq\left(1-\frac{\epsilon}{2(p-1)}\right)(n+K)+2^p \leq \left(1-\frac{\epsilon}{2p-1}\right)n \leq \left(1-\frac{2C}{\log n}\right)n .
\]
An element of $H_p$ is determined by its $2^p$ sections at level $p$. Since $C\geq 2^p$ and $\gamma(0)=1$, we may add $C-2^p$ indices $n_i=0$, and hence
\begin{equation}\label{eq:good}
  \norm{ H_p(n+K) \cap \mathcal D} \leq \sum_{n_1+\dots+n_C \leq \left(1-\frac{2C}{\log n}\right)n}\ \prod_{i=1}^{C} \gamma(n_i).
\end{equation}
By Lemma~\ref{lem:not in D}, applied with $n+K$ in place of $n$ and $A=4C(2p-1)$, there is a constant $C_1$ such that, for $n$ large,
\[ \norm{ Ball(n+K) \cap \mathcal{D}^c } \leq \exp \left( C_1 \frac{n \log(\log (n))}{\log (n)} \right), \]
for some constant $C_1$.

Substituting this and \eqref{eq:good} into \eqref{eq:split}, we see that $f=\gamma$ satisfies \eqref{eq:recursion}. Note that $C\geq2^p\geq8$. The result now follows from Lemma~\ref{lem:ers lemma}.
\end{proof}

\begin{proof}[Proof of Theorem \ref{thm:main}]
The growth bounds for $G_p^V$ follow from Propositions \ref{prop:lower_growth_V} and \ref{prop:upper_growth_V}, while those for $G_p^{\mathbb{Z}_2^p}$ follow from Propositions \ref{prop:lower_growth_Z2p} and \ref{prop:upper_growth_Z2p}. In particular, both groups have intermediate growth.
\end{proof}

\section{Conclusion}

We studied the groups $G_p^U$ associated with the subgroups $U\le\mathbb{Z}_2^p$ that are invariant under the cyclic shift, that is, with the binary cyclic codes of length $p$, where $p\ge3$ is odd. For an odd prime $p$, there are exactly $2^{1+(p-1)/\operatorname{ord}_p(2)}$ such subgroups.

For $U=V$, the group is a torsion group, and its intermediate growth with the upper bound of the form $\exp(n^{\alpha})$. For $U=\mathbb{Z}_2^p$, the group has elements of infinite order, and we showed that, for every $\epsilon>0$,
\[
  \exp\left(\frac{n}{\log^{2+\epsilon}n}\right)\preceq\gamma_{\mathbb{Z}_2^p}(n) \preceq\exp\left(\frac{n\log\log n}{\log n}\right).
\]

These results also determine which groups in the family have intermediate growth, namely those with $\dim U\ge2$. Indeed, $G_p^U$ is a subgroup of $G_p^{\mathbb{Z}_2^p}$, so its growth is subexponential. If $\dim U\ge2$, then $U\cap V\neq0$, so $G_p^U$ contains the infinite torsion group $G_p^{U\cap V}$ and therefore does not have polynomial growth. If $\dim U\le1$, then $G_p^U$ is either the group of order two or the infinite dihedral group.

\newpage

\bibliographystyle{amsplain}
\bibliography{references}

\end{document}

%% file: 0_Abstract.tex
\begin{abstract}
For an odd integer $p\geq 3$, we associate with each subgroup $U\leq\mathbb{Z}_2^p$ that is invariant under the cyclic shift a spinal group $G_p^U$ acting on the binary rooted tree. It is generated by the rooted automorphism $a$ and the directed automorphisms with periodic spinal representation $u^\infty$, $u\in U$. For an odd prime $p$, we show that there are exactly $2^{1+(p-1)/\mathrm{ord}_p(2)}$ such subgroups, where $\mathrm{ord}_p(2)$
is the multiplicative order of $2$ modulo $p$. When $p=3$, the construction recovers the first Grigorchuk group and Grigorchuk's overgroup. We then study the growth of $G_p^U$ when $U$ is the subgroup $V$ of even-weight vectors and when $U=\mathbb{Z}_2^p$, and prove that both groups have intermediate growth, with explicit lower and upper bounds.
\end{abstract}